\documentclass[11pt,reqno]{amsart}

\usepackage[T1]{fontenc}
\usepackage{lmodern}
\usepackage[margin=0.84in]{geometry}
\usepackage{microtype}
\usepackage{verbatim}
\usepackage[textsize=scriptsize]{todonotes}
\usepackage{mathtools,amssymb}

\usepackage[hidelinks]{hyperref}
\usepackage{aliascnt} 
\usepackage[nameinlink,noabbrev]{cleveref}

\usepackage{booktabs}

\theoremstyle{plain}
\newtheorem{theorem}{Theorem}[section]
\newaliascnt{lemma}{theorem}
\newtheorem{lemma}[lemma]{Lemma}
\aliascntresetthe{lemma}
\newaliascnt{proposition}{theorem}
\newtheorem{proposition}[proposition]{Proposition}
\aliascntresetthe{proposition}
\newaliascnt{corollary}{theorem}
\newtheorem{corollary}[corollary]{Corollary}
\aliascntresetthe{corollary}
\newaliascnt{conjecture}{theorem}

\aliascntresetthe{conjecture}

\newtheorem{maintheorem}{Theorem}

\newaliascnt{mainconjecture}{maintheorem}
\newtheorem{mainconjecture}[mainconjecture]{Conjecture}
\aliascntresetthe{mainconjecture}
\newaliascnt{maincorollary}{maintheorem}
\newtheorem{maincorollary}[maincorollary]{Corollary}
\aliascntresetthe{maincorollary}
\crefalias{maintheorem}{theorem}
\crefalias{mainconjecture}{conjecture}
\crefalias{maincorollary}{corollary}

\theoremstyle{definition}
\newaliascnt{definition}{theorem}
\newtheorem{definition}[definition]{Definition}
\aliascntresetthe{definition}
\newaliascnt{remark}{theorem}
\newtheorem{remark}[remark]{Remark}
\aliascntresetthe{remark}
\newaliascnt{example}{theorem}
\newtheorem{example}[example]{Example}
\aliascntresetthe{example}

\theoremstyle{remark}

\crefname{conjecture}{conjecture}{conjectures}
\Crefname{conjecture}{Conjecture}{Conjectures}

\newcommand{\Z}{\mathbb{Z}}
\newcommand{\eps}{\varepsilon}
\newcommand{\pair}[2]{\left\langle #1,#2\right\rangle}

\newcommand{\NN}{\mathbf{N}}

\DeclareMathOperator{\height}{ht}

\DeclareMathOperator{\sort}{sort}
\DeclareMathOperator{\row}{row}
\DeclareMathOperator{\wt}{wt}

\DeclareMathOperator{\charge}{charge}
\newcommand{\SSYT}{\operatorname{SSYT}}
\newcommand{\tab}[1]{\langle #1\rangle}
\newcommand{\Stab}{\mathrm{Stab}}
\newcommand{\te}{\tilde e}
\newcommand{\tf}{\tilde f}

\numberwithin{equation}{section}
\allowdisplaybreaks

\usepackage{tikz}
\usepackage{ytableau}
\usepackage{graphicx}

\usetikzlibrary{arrows.meta}
\ytableausetup{smalltableaux,centertableaux}

\title{Dual Pre-canonical bases and Catalan symmetric functions}

\author{Daniel Arias}
\address{Instituto de Matemáticas, Universidad de Talca, Chile}
\email{ariasdaniel1596@hotmail.com}

\author{David Plaza}
\address{Instituto de Matemáticas, Universidad de Talca, Chile}
\email{dplaza@utalca.cl}

\author{Yamil Sagurie}
\address{Instituto de Matemáticas, Universidad de Talca, Chile}
\email{fsagurie@gmail.com}

\date{}

\begin{document}

\begin{abstract}
We show that Lascoux's atomic polynomials in type $A_{n-1}$ are the Schur coefficients of an explicit family of Catalan symmetric functions.
More precisely, for each partition $\mu$ with at most $n$ parts, we identify the element indexed by $\mu$ in the dual of the second pre-canonical basis with the Catalan symmetric function associated to $\mu$ and the root ideal $\Psi_2(\mu)$.
The tableau formula of Blasiak, Morse, and Pun then expresses each atomic polynomial as the charge generating function of certain katabolizable tableaux, giving an alternative proof of the atomic decomposition of Schur functions.
We prove that these tableaux are precisely the heads of the connected components of the modified crystal graph of Lecouvey and Lenart.
For each $2\leq k\leq n$, we give explicit root ideals $\Psi_k(\mu)$ and conjecture that the associated Catalan symmetric functions form the dual of the $k$-th pre-canonical basis.
\end{abstract}

\maketitle

\section{Introduction}\label{sec:introduction}

\subsection{Schur positivity and Catalan symmetric functions}\label{subsec:schur-positivity}
Schur positivity is a central phenomenon in algebraic combinatorics, often
reflecting underlying geometric or combinatorial structures. Blasiak, Morse,
and Pun~\cite[Theorem~2.18]{BMP24} proved that Catalan symmetric functions are
Schur positive by expressing their Schur coefficients as charge generating
functions for certain katabolizable tableaux. The rich combinatorics behind this formula makes it natural to ask
which other Schur-positive families can be realized as Catalan symmetric
functions and what can be learned about them from such a realization. Perhaps
the most striking example comes from the theory of $k$-Schur functions
initiated by Lapointe, Lascoux, and Morse~\cite{LLM03}. 
Blasiak, Morse, Pun, and Summers~\cite[Theorems~2.4 and~2.6]{BMPS}
realized the graded $k$-Schur functions as Catalan symmetric functions
and used this realization to prove that each expands positively in the
$(k+1)$-Schur basis.
In this paper we explore this idea for the dual pre-canonical bases. 

Libedinsky, Patimo, and the second author introduced pre-canonical bases to
interpolate between the standard and Kazhdan--Lusztig bases of spherical Hecke
algebras. In type~$A$, they conjectured that each element of the $(k+1)$-st
basis expands positively in the $k$-th and proved the case
$k=1$~\cite[Conjecture~1.6]{LPP22}. The second and third authors proved the
general branching rule in~\cite[Theorem~C]{PS26}.
In type $A_{n-1}$, the Satake isomorphism identifies the first and last
pre-canonical bases with the Hall--Littlewood and Schur bases, respectively.
Iterating the branching rule from the $n$-th basis down to the $k$-th
therefore gives a positive expansion of each Schur function in the $k$-th
pre-canonical basis. By Hall self-duality of the Schur basis, the same
coefficients give the Schur expansions of the dual basis elements.

For $2\le k\le n$, we conjecture that the element indexed by $\mu$ in the dual
of the $k$-th pre-canonical basis is a Catalan symmetric function for an
explicit root ideal $\Psi_k(\mu)$. We prove this for $k=2$, where the Schur
coefficients are the atomic polynomials. The tableau formula of~\cite{BMP24}
then expresses these polynomials as charge generating functions for certain
katabolizable tableaux.

The atomic decomposition of Kostka--Foulkes polynomials was first stated
by Lascoux~\cite{Lascoux91} and proved by Shimozono~\cite{Shimozono01} in
the broader setting of generalized Kostka polynomials. Lecouvey and
Lenart~\cite{LL21} realized the atoms as connected components of a modified
graph on the dominant part of a highest weight crystal. Patimo~\cite{Patimo24}
described the decomposition on the full crystal and expressed the grading
shift of each atom in terms of its atomic number.

In the construction of Lecouvey and Lenart, the atomic polynomials are
charge generating functions for the heads of the atomic components. These
heads can be characterized by the vanishing of certain modified crystal
operators without constructing the whole graph. Our second main result
identifies them with the katabolizable tableaux in the Catalan formula.

\subsection{The conjecture}\label{subsec:conjecture}
\label{subsec:catalan}\label{subsec:precanonical}

Fix $n\ge2$, write $\mathbf{x}=(x_1,\ldots,x_n)$, and set $\Lambda_n=\mathbb{Q}(q)[x_1,\ldots,x_n]^{S_n}$.
Throughout, partitions have at most $n$ parts and are padded with
zeros to length $n$.
Let $e_1,\ldots,e_n$ be the standard basis of $\mathbb{R}^n$.
We identify each positive root $e_i-e_j$ of type $A_{n-1}$ with
the pair $(i,j)$, and write
$\Delta_n^+=\{(i,j):1\le i<j\le n\}$.
A subset $\Psi\subseteq\Delta_n^+$ is a \emph{root ideal} if
\[
(i,j)\in\Psi,\qquad 1\le a\le i<j\le b\le n
\quad\Longrightarrow\quad
(a,b)\in\Psi.
\]

\begin{definition}
For a root ideal $\Psi\subseteq\Delta_n^+$ and a partition $\mu$,
the associated \emph{Catalan symmetric function} is
\begin{equation}\label{eq:catalan-definition}
H_{\Psi,\mu}(\mathbf{x};q)
=\prod_{(i,j)\in\Psi}(1-qR_{ij})^{-1}s_\mu(\mathbf{x}).
\end{equation}
\end{definition}

Here $s_\mu$ denotes the Schur function indexed by $\mu$. Expand each factor
as a geometric series, letting $R_{ij}$ act on the index by adding $e_i-e_j$.
After applying all operators in a term, straighten the resulting index
$\gamma$ by the rule
\begin{equation}\label{eq:schur-straightening}
s_\gamma(\mathbf{x})=
\begin{cases}
\operatorname{sgn}(w_\gamma)\,
s_{\operatorname{sort}(\gamma+\rho)-\rho}(\mathbf{x}),
&\text{if $\gamma+\rho$ has distinct nonnegative entries},\\[4pt]
0,&\text{otherwise}.
\end{cases}
\end{equation}
Here $\rho=(n-1,n-2,\ldots,0)$, $\operatorname{sort}$ denotes
decreasing rearrangement, and $w_\gamma$ is the unique permutation
sorting $\gamma+\rho$ when its entries are distinct.
Only finitely many terms in \cref{eq:catalan-definition}
survive straightening.

The extremal root ideals recover modified Hall--Littlewood
polynomials and Schur functions:
\begin{equation}\label{eq: extremal cases}
    H_{\Delta_n^+,\mu}(\mathbf{x};q)=Q'_\mu(\mathbf{x};q),
\qquad
H_{\varnothing,\mu}(\mathbf{x};q)=s_\mu(\mathbf{x}).
\end{equation}

The general positivity theorem of~\cite{BMP24} gives
\begin{equation}\label{eq:catalan-schur-expansion}
H_{\Psi,\mu}(\mathbf{x};q)
=\sum_{\lambda\vdash|\mu|}
c_{\lambda,\mu}^{\Psi}(q)s_\lambda(\mathbf{x}),
\qquad
c_{\lambda,\mu}^{\Psi}(q)\in\mathbb Z_{\ge0}[q].
\end{equation}

We now introduce the pre-canonical bases of $\Lambda_n$. 
For $1\le k\le n$, let
\[
  \Delta_n^{\ge k}=\{(i,j)\in\Delta_n^+ : j-i\ge k\}
\]
be the set of positive roots of height at least $k$.
The symmetric-function form of the definition in~\cite{LPP22}
is as follows. For a partition $\lambda$ and $2\le k\le n$, define
\begin{equation}\label{eq:precanonical}
\NN_\lambda^{(k)}(\mathbf{x};q)
=\sum_{I\subseteq\Delta_n^{\ge k}}(-q)^{|I|}
s_{\lambda-\sum_{(i,j)\in I}(e_i-e_j)}(\mathbf{x}).
\end{equation}
For $k=1$, take the same sum with $\Delta_n^{\ge1}=\Delta_n^+$ and divide by
\[
W_\lambda(q)=\sum_{\substack{\sigma\in S_n\\\sigma\lambda=\lambda}}q^{\ell(\sigma)},
\]
where $\ell(\sigma)$ is the length of $\sigma$ and the stabilizer includes
permutations of the zero parts of $\lambda$.

For each $k$, the functions $\NN_\lambda^{(k)}$ form the
\emph{$k$th pre-canonical basis} of $\Lambda_n$. Its endpoints are
\[
\NN_\lambda^{(1)}(\mathbf{x};q)=P_\lambda(\mathbf{x};q),
\qquad
\NN_\lambda^{(n)}(\mathbf{x};q)=s_\lambda(\mathbf{x}),
\]
where $P_\lambda$ denotes the ordinary Hall--Littlewood polynomial.

For $1\le k\le n$, iterating the positive branching rule of
\Cref{subsec:schur-positivity} from the Schur basis to the $k$-th
pre-canonical basis gives
\begin{equation}\label{eq:schur-precanonical}
s_\lambda
=\sum_{\mu\vdash|\lambda|}
a_{\lambda,\mu}^{(k)}(q)\NN_\mu^{(k)},
\qquad
a_{\lambda,\mu}^{(k)}(q)\in\mathbb Z_{\ge0}[q].
\end{equation}

To pass to the dual bases, equip $\Lambda_n$ with the $\mathbb Q(q)$-bilinear Hall scalar
product determined by
$\langle s_\lambda,s_\mu\rangle=\delta_{\lambda,\mu}$.
Define the dual pre-canonical basis $\{D_\mu^{(k)}\}$ by
\[
\langle \NN_\lambda^{(k)},D_\mu^{(k)}\rangle
=\delta_{\lambda,\mu}.
\]
Pairing \cref{eq:schur-precanonical} with $D_\mu^{(k)}$ yields
\begin{equation}\label{eq:dual-schur-expansion}
D_\mu^{(k)}
=\sum_{\lambda\vdash|\mu|}
a_{\lambda,\mu}^{(k)}(q)s_\lambda.
\end{equation}
Thus the dual pre-canonical basis elements are Schur positive. In light
of the discussion in \S\ref{subsec:schur-positivity}, we ask whether each
$D_\mu^{(k)}$ can be realized as a Catalan symmetric function $H_{\Psi,\mu}$
for some root ideal $\Psi$. At the two endpoints, \eqref{eq: extremal cases}
gives $D_\mu^{(1)}=Q'_\mu=H_{\Delta_n^+,\mu}$ and
$D_\mu^{(n)}=s_\mu=H_{\varnothing,\mu}$.

For intermediate $k$, a natural first candidate is $\Delta_n^{\ge k}$,
the root ideal appearing in \eqref{eq:precanonical}. We illustrate  this choice
for two partitions when $n=4$ and $k=2$.
We remark that $\Delta_4^{\ge2}=\{(1,3),(2,4),(1,4)   \}$.

\begin{example}\label{ex:catalan-distinct-parts}
Let $\mu=(3,2,1,0)$.  In \cref{eq:catalan-definition}, only the identity
and $R_{13}$ give nonzero terms after straightening, so
\[
H_{\Delta_4^{\ge2},\mu}=s_{(3,2,1)}+q\,s_{(4,2)}.
\]
Pairing this expression with $\NN_\lambda^{(2)}$ using
\eqref{eq:precanonical} gives $\delta_{\lambda,\mu}$. Thus
$H_{\Delta_4^{\ge2},\mu}=D_\mu^{(2)}$.
\end{example}

\begin{example}\label{ex:catalan-equal-parts}
Let $\mu=(1,1,1,1)$. The same calculation gives
\[
\begin{aligned}
H_{\Delta_4^{\ge2},\mu}
&=s_{(1,1,1,1)}+q\,s_{(2,1,1)}+q^2s_{(2,2)},\\
D_\mu^{(2)}
&=s_{(1,1,1,1)}+(q+q^2)s_{(2,1,1)}
  +q^2s_{(2,2)}+q^3s_{(3,1)}.
\end{aligned}
\]
Thus
$H_{\Delta_4^{\ge2},\mu}\neq D_\mu^{(2)}$.
\end{example}

Examining further examples, we found that the discrepancies arose when
adjacent parts of $\mu$ were equal. This led us to adjoin roots of height
$k-1$ to $\Delta_n^{\ge k}$ according to the positions of these equalities.

\begin{definition}\label{def:conjectural-root-ideal}
For a partition $\mu$ with at most $n$ parts and $2\le k\le n$, set
\begin{equation}\label{eq:conjectural-root-ideal}
\Psi_k(\mu)
=\Delta_n^{\ge k}
\;\cup\;
\bigl\{(i,i+k-1):
2\le i\le n-k+1,\ \mu_{i-1}=\mu_i\bigr\}.
\end{equation}
\end{definition}

Since $\Delta_n^{\ge k}$ contains all roots of height at least $k$,
adjoining the indicated roots of height $k-1$ gives a root ideal.
This leaves the ideal in \Cref{ex:catalan-distinct-parts} unchanged and adds
$(2,3)$ and $(3,4)$ in \Cref{ex:catalan-equal-parts}, giving $D_\mu^{(2)}$ in
both examples.

\begin{mainconjecture}\label{conj:catalan-duals}
For every partition $\mu$ with at most $n$ parts and every
$2\le k\le n$,
\[
D_\mu^{(k)}(\mathbf{x};q)
=H_{\Psi_k(\mu),\mu}(\mathbf{x};q).
\]
\end{mainconjecture}

By duality, \Cref{conj:catalan-duals} is equivalent to the identities
\begin{equation}\label{eq: CONJ A}
 \langle \NN_\lambda^{(k)},H_{\Psi_k(\mu),\mu}\rangle
=\delta_{\lambda,\mu}
\qquad (2\le k\le n).   
\end{equation}

By homogeneity, it suffices to consider partitions $\lambda$ and $\mu$
of the same size, each with at most $n$ parts. We prove the case $k=2$
in \Cref{thm:atomic-catalan-duality}. The case $k=n$ is immediate since
$\Psi_n(\mu)=\varnothing$ and $\NN_\lambda^{(n)}=s_\lambda$.
For $4\le n\le 10$, we verified \eqref{eq: CONJ A} by computer for every
$3\le k\le n-1$ and every such pair with $|\lambda|=|\mu|\le a_n$,
using the bounds in \Cref{tab:verification}. 

\begin{table}[ht]
    \centering
    \begin{tabular}{|c|c|c|c|c|c|c|c|}\hline
        $n$   & 4   & 5  & 6  & 7  & 8  & 9  & 10 \\
        \hline
        $a_n$ & 117 & 63 & 41 & 27 & 26 & 20 & 6 \\ \hline
    \end{tabular}
    \medskip
    \caption{Degree bounds for the verification of \Cref{conj:catalan-duals}.}
    \label{tab:verification}
\end{table}

\subsection{Main results}\label{subsec:main-results}\label{subsec:atomic-heads}

Our first main theorem establishes \Cref{conj:catalan-duals} for $k=2$.

\begin{maintheorem}\label{thm:atomic-catalan-duality}
For every partition $\mu$ with at most $n$ parts,
\[
D_\mu^{(2)}(\mathbf{x};q)=H_{\Psi_2(\mu),\mu}(\mathbf{x};q).
\]
\end{maintheorem}

We prove \Cref{thm:atomic-catalan-duality} in \Cref{sec:proof} by establishing
the case $k=2$ of \eqref{eq: CONJ A}.
By the anti-atomic formula of Libedinsky, Patimo, and the second
author~\cite[Theorem~3.1]{LPP22}, the case $k=2$ of
\eqref{eq:schur-precanonical} is the atomic decomposition, and its
coefficients $a_{\lambda,\mu}^{(2)}(q)$ are the \emph{atomic polynomials}.
Comparing Schur coefficients in \Cref{thm:atomic-catalan-duality} gives
\begin{equation}\label{eq:atomic-catalan-coefficient}
a_{\lambda,\mu}^{(2)}(q)=c_{\lambda,\mu}^{\Psi_2(\mu)}(q).
\end{equation}

To apply the tableau formula of Blasiak, Morse, and Pun, recall
from~\cite[Equation~(2.3)]{BMP24} that the tuple $\mathbf n(\Psi)$ has
coordinates
\[
n_i(\Psi)=1+\#\{j:i<j\le n,\ (i,j)\notin\Psi\},\qquad 1\le i<n.
\]
The roots missing from $\Psi_2(\mu)$ are $(1,2)$ and the simple roots
$(i,i+1)$ with $2\le i<n$ and $\mu_{i-1}>\mu_i$. Thus, for $1\le i<n$,
\begin{equation}\label{eq:atomic-katabolism-parameters}
n_i(\Psi_2(\mu))=
\begin{cases}
1,&2\le i<n\text{ and }\mu_{i-1}=\mu_i,\\
2,&\text{otherwise}.
\end{cases}
\end{equation}
Write $\SSYT(\lambda)$ for the set of semistandard Young tableaux of shape
$\lambda$ with entries in $\{1,\ldots,n\}$, and $\SSYT(\lambda,\mu)$ for those
in which each $i$ occurs $\mu_i$ times. Let $\mathcal A_{BMP}(\lambda,\mu)$ be
the subset of $\SSYT(\lambda,\mu)$ consisting of the $\mathbf
n(\Psi_2(\mu))$-katabolizable tableaux in the sense
of~\cite[Definition~2.15]{BMP24}.

\begin{maincorollary}\label{cor:atomic-tableau-formula}
For partitions $\lambda$ and $\mu$ of the same size with at most $n$ parts,
\begin{equation}\label{eq:atomic-tableau-formula}
a_{\lambda,\mu}^{(2)}(q)=\sum_{T\in\mathcal A_{BMP}(\lambda,\mu)}q^{\operatorname{charge}(T)},
\end{equation}
where $\operatorname{charge}$ is the Lascoux--Sch\"utzenberger charge statistic.
\end{maincorollary}

\begin{proof}
By~\cite[Theorem~2.18]{BMP24}, the sum is the Schur coefficient
$c_{\lambda,\mu}^{\Psi_2(\mu)}(q)$. Now apply
\eqref{eq:atomic-catalan-coefficient}.
\end{proof}

This gives a direct proof of the nonnegativity of the atomic polynomials. We
give an explicit test for membership in $\mathcal A_{BMP}(\lambda,\mu)$ in
\Cref{def:BMP} and show in \Cref{rem:BMP} that it agrees with the test
of~\cite{BMP24}.

In the modified graph of Lecouvey and Lenart on tableaux of shape $\lambda$
and partition content, each connected component has a unique vertex of maximal
content in dominance order, called its \emph{head} (see
\Cref{def:graph,thm:LL}). Write $\mathcal A_{LL}(\lambda,\mu)$ for the heads
of content $\mu$. By~\cite[Theorem~6.5]{LL21}, their charge generating
function is also $a_{\lambda,\mu}^{(2)}(q)$. Together with
\Cref{cor:atomic-tableau-formula}, this implies the existence of a
charge-preserving bijection between the two sets. Our second main theorem
shows that the identity map gives such a bijection.

\begin{maintheorem}\label{thm:atomic-heads-intro}
For all partitions $\lambda$ and $\mu$ of the same size with at most $n$ parts,
\[
\mathcal A_{BMP}(\lambda,\mu)=\mathcal A_{LL}(\lambda,\mu).
\]
\end{maintheorem}

We prove this in \Cref{thm:main}.
More generally, if \Cref{conj:catalan-duals} holds, then
\cite[Theorem~2.18]{BMP24} gives, for every $2\le k\le n$,
\[
a_{\lambda,\mu}^{(k)}(q)
=\sum_{\substack{T\in\operatorname{SSYT}(\lambda,\mu)\\
T\text{ is }\mathbf n(\Psi_k(\mu))\text{-katabolizable}}}q^{\operatorname{charge}(T)}.
\]
For $k=2$, \Cref{thm:atomic-heads-intro} identifies the katabolizable tableaux
with the heads of the atomic components of Lecouvey and Lenart. If
\Cref{conj:catalan-duals} holds, it would be natural to look for an analogous
crystal structure for each $2<k<n$, one in which the heads of the connected
components are precisely the katabolizable tableaux in the corresponding formula.

\subsection*{AI Declaration}
We used GPT-6.2 Sol to write code for experiments with tableaux and for
the computational verification of \Cref{conj:catalan-duals} described
above. We also used it to explore a possible proof of the
conjecture for arbitrary $k$. This search did not yield a general proof.
It helped us establish the equality in Theorem~D, write up its proof,
and revise and improve the exposition of the paper. We take full responsibility for
the mathematical arguments and the final text.

\section{Proof of \Cref{thm:atomic-catalan-duality}}\label{sec:proof}

In this section we prove \Cref{thm:atomic-catalan-duality}, using
the notation and conventions of \S\ref{sec:introduction}.
We expand $H_{\Psi_2(\mu),\mu}$ in terms of the functions associated with
the full root ideal and evaluate its pairing with each element of the
second pre-canonical basis.
Throughout, $d\ge0$ is fixed. We suppress $\mathbf{x}$ and $q$
from the notation when no confusion can arise.

\subsection{Notation and the basic pairing identity}

Put $\alpha_i=e_i-e_{i+1}$ for $1\le i<n$.
For an integer vector $\gamma\in\mathbb Z^n$, write
$|\gamma|=\sum_{j=1}^n\gamma_j$.
For vectors $\gamma,\lambda\in\mathbb Z^n$ with
$|\gamma|=|\lambda|$, write $\gamma\preceq\lambda$ if
\[
\sum_{j=1}^r\gamma_j\le\sum_{j=1}^r\lambda_j
\qquad\text{for every }1\le r\le n.
\]
For partitions this is dominance order. We write
$\gamma\prec\lambda$ when $\gamma\preceq\lambda$ and
$\gamma\ne\lambda$.

Every vector $\beta\in\mathbb Z^n$ with $|\beta|=0$ has a
unique expression
\[
\beta=\sum_{i=1}^{n-1}c_i\alpha_i,
\qquad c_i=\sum_{j=1}^i\beta_j.
\]
In particular, $\mu\preceq\lambda$ if and only if
$\lambda-\mu$ is a nonnegative integral linear combination
of the simple roots. Define
\[
\height(\beta)=\sum_{i=1}^{n-1}c_i.
\]
This is linear, satisfies $\height(e_i-e_j)=j-i$ for $i<j$,
and gives $\height(\lambda-\mu)\ge0$ whenever
$\mu\preceq\lambda$.

We use the raising-operator formula in
\eqref{eq:catalan-definition} also for arbitrary integer labels,
with the same Schur straightening convention, and abbreviate
\[
F_\gamma=H_{\Delta_n^+,\gamma}.
\]
For a partition $\nu$, this is the modified Hall--Littlewood
polynomial $Q'_\nu$, as recalled in \eqref{eq: extremal cases}.
We first express $H_{\Psi_2(\mu),\mu}$ in terms of the
functions $F_\gamma$ by removing the simple roots absent
from $\Psi_2(\mu)$.

\begin{definition}
For a partition $\mu$, set
\begin{equation}\label{eq:S}
S(\mu)=\{1\}\cup\{i:2\le i<n,\ \mu_{i-1}>\mu_i\}.
\end{equation}
For $I\subseteq S(\mu)$, define
\[
\gamma_I=\gamma_I(\mu)=\mu+\sum_{i\in I}\alpha_i.
\]
\end{definition}

\begin{proposition}\label{prop:H-in-F}
For every partition $\mu$,
\begin{equation}\label{eq:IE}
H_{\Psi_2(\mu),\mu}
=\sum_{I\subseteq S(\mu)}(-q)^{|I|}F_{\gamma_I}.
\end{equation}
\end{proposition}

\begin{proof}
By \eqref{eq:S} and the case $k=2$ of \eqref{eq:conjectural-root-ideal},
\[
\Delta_n^+\setminus\Psi_2(\mu)
=\{(i,i+1)\mid i\in S(\mu)\}.
\]
Thus, \cite[Proposition~4.7]{BMPS} implies
\begin{equation}
    H_{\Psi_2(\mu),\mu} = \prod_{i\in S(\mu)} (1-qR_{i,i+1})F_{\mu}. 
\end{equation}
Then, the result follows by expanding the product above.
\end{proof}

By \Cref{prop:H-in-F}, computing the pairing of
$\NN_\lambda^{(2)}$ with $H_{\Psi_2(\mu),\mu}$ reduces to
computing its pairings with the functions $F_{\gamma_I}$.
The following identity handles partition labels.

\begin{lemma}\label{lem:basic}
For partitions $\lambda,\nu$ of $d$,
\begin{equation}\label{eq:basic}
 \pair{\NN_\lambda^{(2)}}{F_\nu}
 =
 \begin{cases}
 q^{\height(\lambda-\nu)},&\nu\preceq\lambda,\\
 0,&\nu\not\preceq\lambda.
 \end{cases}
\end{equation}
\end{lemma}

\begin{proof}
This is the Hall-pairing form of~\cite[Corollary~3.7]{LPP22}.
Indeed, in the symmetric-function notation of
\S\ref{subsec:precanonical}, that result reads
\[
\NN_\lambda^{(2)}
=\sum_{\substack{\eta\vdash d\\\eta\preceq\lambda}}
q^{\height(\lambda-\eta)}P_\eta.
\]
Pairing with $F_\nu=Q'_\nu$ gives \eqref{eq:basic}, since
$\pair{P_\eta}{Q'_\nu}=\delta_{\eta,\nu}$.
\end{proof}

\subsection{Sorting the shifted labels}

The vectors $\gamma_I$ in \Cref{prop:H-in-F} need not be
partitions, so \Cref{lem:basic} does not yet apply to every
term. We next sort these vectors, keeping track of the power
of $q$ and the dominance condition. We begin with a single
adjacent exchange.
For $1\le i<n$, let $\sigma_i$ denote the transposition
interchanging the $i$th and $(i+1)$st coordinates.

\begin{lemma}\label{lem:unit}
Let $\gamma\in\mathbb Z^n$ satisfy
$\gamma_{i+1}=\gamma_i+1$ for some $1\le i<n$.
Then
\[
F_\gamma=qF_{\sigma_i\gamma}.
\]
\end{lemma}

\begin{proof}
Set $B=\Delta_n^+\setminus\{\alpha_i\}$.
By \cite[Proposition~4.7]{BMPS} we have
\[
H_{B,\gamma}=(1-qR_{i,i+1})F_{\gamma}=  F_\gamma-qF_{\gamma+\alpha_i}.
\]
Since $\gamma_{i+1}=\gamma_i+1$, we have $\gamma+\alpha_i=\sigma_i\gamma$.
Therefore, it remains to show that $H_{B,\gamma}=0$.

A multiset $M$ of roots in $B$ contributes $q^{|M|}s_{\eta(M)}$ to
$H_{B,\gamma}$, where $\eta(M)=\gamma+\sum_{\beta\in M}\beta$.
Since $\sigma_i(B)=B$, applying $\sigma_i$ to each root
defines an involution $M\mapsto\sigma_i M$ on these multisets.
On the other hand,  $\rho_i=\rho_{i+1}+1$, so $\gamma_{i+1}=\gamma_i+1$ gives
$\gamma_i+\rho_i=\gamma_{i+1}+\rho_{i+1}$. Hence $\sigma_i(\gamma+\rho )= \gamma+\rho $, and
\[
\eta(\sigma_i M)+\rho
=\gamma+\rho+\sum_{\beta\in \sigma_i M}\beta
=\sigma_i\bigl(\eta(M)+\rho\bigr).
\]
By \eqref{eq:schur-straightening}, this gives
$s_{\eta(\sigma_i M)}=-s_{\eta(M)}$. Since $|\sigma_i M|=|M|$, reindexing the sum by $M\mapsto\sigma_i M$
gives $H_{B,\gamma}=-H_{B,\gamma}$, and hence $H_{B,\gamma}=0$, as we wanted to show. 
\end{proof}

The same adjacent exchange also preserves the condition of
being dominated by a partition. This will allow us to test
dominance before sorting the labels.

\begin{lemma}\label{lem:order}
Let $\gamma=(\gamma_1,\ldots,\gamma_n)\in\mathbb Z^n$ and
suppose that $\gamma_{i+1}=\gamma_i+1$ for some $1\le i<n$.
Then, for every partition $\lambda=(\lambda_1,\ldots,\lambda_n)$
satisfying $|\lambda| = |\gamma|$, we have
\[
\gamma\preceq\lambda
\quad\Longleftrightarrow\quad
\sigma_i\gamma\preceq\lambda.
\]
\end{lemma}
\begin{proof}
For an integer vector $\beta\in\Z^n$, we write
\[
G_r(\beta)=\sum_{j=1}^r\beta_j
\qquad(1\le r\le n), \qquad \mbox{and} \qquad G_0(\beta)=0. 
\]
We notice that $\alpha \preceq \beta$ if and only if $G_{r}(\alpha) \leq G_r(\beta)$ for all $1\leq r\leq n$. 

Since $\gamma_{i+1}=\gamma_i+1$, we have
\begin{equation} \label{eq: G-cases}
 G_r(\sigma_i\gamma)=
\begin{cases}
G_r(\gamma)+1,&r=i,\\
G_r(\gamma),&r\ne i.
\end{cases}   
\end{equation}
Thus $\sigma_i\gamma\preceq\lambda$ implies
$\gamma\preceq\lambda$.

Conversely, suppose that $\gamma\preceq\lambda$. 
By \eqref{eq: G-cases} to show  $\sigma_i\gamma\preceq\lambda$, it suffices to prove
that 
\begin{equation}\label{eq: G-needed}
    G_i(\lambda)\ge G_i(\gamma)+1.
\end{equation}
Using
$\lambda_i\ge\lambda_{i+1}$, dominance, and
$\gamma_{i+1}=\gamma_i+1$, we obtain
\begin{equation}
  \begin{array}{rl}
     2G_i(\lambda)  & = G_{i-1}(\lambda)+G_{i+1}(\lambda) + (\lambda_i-\lambda_{i+1}) \\
       &  \ge G_{i-1}(\lambda)+G_{i+1}(\lambda) \\
       & \ge G_{i-1}(\gamma)+G_{i+1}(\gamma)\\
       & =2G_i(\gamma)+1.
  \end{array}  
\end{equation}
Thus $G_i(\lambda)>G_i(\gamma)$. Since both are integers,
$G_i(\lambda)\ge G_i(\gamma)+1$, as required.
\end{proof}

To apply \Cref{lem:unit} and \Cref{lem:order} when sorting $\gamma_I$, we first
show that each entry of $\gamma_I$ exceeds any earlier entry by at
most one.

\begin{lemma}\label{lem:unit-differences}
Let $\mu=(\mu_1,\ldots,\mu_n)$ be a partition and $I\subseteq S(\mu)$.
Then, for every $1\le r<t\le n$,
\[
(\gamma_I)_t\leq (\gamma_I)_r+1.
\]
\end{lemma}

\begin{proof}
Recall that 
$$\gamma_I=\mu+\sum_{j\in I}(e_j-e_{j+1}).$$
Therefore, $\mu_r \leq (\gamma_I)_r+1$ for every $r$.

We claim that $(\gamma_I)_t\le\mu_{t-1}$ for $2\le t\le n$.
If $t\notin I$, then $(\gamma_I)_t\le\mu_t\le\mu_{t-1}$.
If $t\in I$, then $t\in S(\mu)$ and $t>1$, so
$\mu_{t-1}>\mu_t$ by \eqref{eq:S}. Hence
$(\gamma_I)_t\le\mu_t+1\le\mu_{t-1}$.

Thus, for $r<t$, we have
\[
(\gamma_I)_t\le\mu_{t-1}\le\mu_r\le(\gamma_I)_r+1,
\]
as required.
\end{proof}

\begin{definition}
An \emph{inversion} of $\beta\in\mathbb Z^n$ is a pair $(r,t)$
such that $1\le r<t\le n$ and $\beta_r<\beta_t$. We denote the
number of inversions of $\beta$ by $\operatorname{inv}(\beta)$.
\end{definition}

Each exchange of two adjacent entries that are out of order removes
one inversion. Thus sorting $\beta$ into weakly decreasing order by
such exchanges takes exactly $\operatorname{inv}(\beta)$ steps.
Under the bound in \Cref{lem:unit-differences}, we can apply
\Cref{lem:unit,lem:order} at each step, as the following lemma shows.

\begin{lemma}\label{lem:sorting}
Let $\beta\in\mathbb Z^n$ satisfy
$\beta_t\leq \beta_r+ 1$
for all $1\leq r<t\leq n$, and put $\nu=\sort(\beta)$.
Then
\[
F_\beta=q^{\operatorname{inv}(\beta)}F_\nu
\qquad \text{and} \qquad
\height(\nu-\beta)=\operatorname{inv}(\beta).
\]
Moreover, for every partition $\lambda$ satisfying
$|\lambda| = |\beta|$, we have
\[
\beta\preceq\lambda
\quad\Longleftrightarrow\quad
\nu\preceq\lambda.
\]
\end{lemma}

\begin{proof}
We argue by induction on $m\coloneqq \operatorname{inv}(\beta)$.
If $m=0$, then $\beta$ is weakly decreasing, so $\nu=\beta$
and all assertions are immediate.

Suppose $m>0$. Since $\beta$ is not weakly decreasing,
there exists $i$ with $\beta_i<\beta_{i+1}$.
The hypothesis and integrality imply
$\beta_{i+1}=\beta_i+1$.
Set $\beta'=\sigma_i\beta$. Then
\[
\sort(\beta')=\nu
\qquad \text{and} \qquad
\operatorname{inv}(\beta')=m-1.
\]

We claim that $\beta'_t\leq\beta'_r+1$ for every $r<t$.
Fix such a pair. Since $\sigma_i$ interchanges two consecutive
indices, we have $\sigma_i(r)<\sigma_i(t)$ unless $(r,t)=(i,i+1)$.
For every pair other than $(i,i+1)$, we may therefore apply the
hypothesis on $\beta$ at the indices $\sigma_i(r),\sigma_i(t)$ to get
\[
\beta'_t=\beta_{\sigma_i(t)}
\leq\beta_{\sigma_i(r)}+1=\beta'_r+1.
\]
For the remaining pair, $\beta'_{i+1}=\beta_i<\beta_{i+1}=\beta'_i$,
so the required inequality holds as well. We may now apply the
induction hypothesis to $\beta'$.
By \Cref{lem:unit} and induction,
\[
F_\beta=qF_{\beta'}
=q\,q^{m-1}F_\nu=q^mF_\nu.
\]
Furthermore, $\beta'=\beta+\alpha_i$, so
\[
\height(\nu-\beta)
=\height(\nu-\beta')+\height(\alpha_i)
=(m-1)+1=m.
\]
Finally, \Cref{lem:order} and induction give
\[
\beta\preceq\lambda
\quad\Longleftrightarrow\quad
\beta'\preceq\lambda
\quad\Longleftrightarrow\quad
\nu\preceq\lambda.
\]
\end{proof}

Combining \Cref{lem:unit-differences,lem:sorting} gives the
following formulas for the labels in \eqref{eq:IE}.

\begin{corollary}\label{cor:binary}
Let $\mu$ be a partition, let $I\subseteq S(\mu)$ and set
$\nu_I=\sort(\gamma_I)$.
Then
\begin{align}
F_{\gamma_I}
&=q^{\operatorname{inv}(\gamma_I)}F_{\nu_I},
\label{eq:sort}\\
\height(\nu_I-\mu)
&=|I|+\operatorname{inv}(\gamma_I).
\label{eq:height}
\end{align}
Moreover, for every partition $\lambda$ with $|\lambda|=|\mu|$,
\begin{equation}\label{eq:bounds}
\gamma_I\preceq\lambda
\quad\Longleftrightarrow\quad
\nu_I\preceq\lambda.
\end{equation}
\end{corollary}

\begin{proof}
By \Cref{lem:unit-differences}, the vector $\gamma_I$
satisfies the hypothesis of \Cref{lem:sorting}.
Applying that lemma gives \eqref{eq:sort}, \eqref{eq:bounds},
and
\[
\height(\nu_I-\gamma_I)=\operatorname{inv}(\gamma_I).
\]
Since each simple root has height one,
\[
\height(\gamma_I-\mu)
=\height\left(\sum_{i\in I}\alpha_i\right)=|I|.
\]
Adding these two equalities proves \eqref{eq:height}.
\end{proof}

Sorting does not guarantee that the coordinates are nonnegative.
The next remark explains why this causes no difficulty when
applying \Cref{lem:basic}.

\begin{remark}\label{rem:nonpartition-labels}
The vector $\nu_I$ is weakly decreasing, but need not be a
partition. If it is not a partition, then $(\nu_I)_n<0$, and
the following hold:
\begin{enumerate}
    \item $F_{\nu_I}=0$.
    \item $\nu_I\not\preceq\lambda$ for every partition $\lambda$
    satisfying $|\lambda|=|\nu_I|$.
\end{enumerate}

For the first claim, expanding the raising-operator product
defining $F_{\nu_I}$ as geometric series produces terms indexed
by vectors $\eta$ obtained from $\nu_I$ by adding positive roots.
Since these additions never increase the last coordinate,
every such vector satisfies
\[
\eta_n\le(\nu_I)_n<0.
\]
As $\rho_n=0$, the vector $\eta+\rho$ also has a negative
last coordinate. Thus every resulting Schur function $s_\eta$
vanishes by \cref{eq:schur-straightening}, and consequently
$F_{\nu_I}=0$.

For the second claim, let $\lambda$ be a partition with
$|\lambda|=|\nu_I|$. Then
\[
\sum_{j=1}^{n-1}(\nu_I)_j
=|\nu_I|-(\nu_I)_n
>|\lambda|
\ge\sum_{j=1}^{n-1}\lambda_j.
\]
Thus the dominance inequality fails at position $n-1$.
\end{remark}

\subsection{Proof of the duality}

The preceding results reduce the desired pairing to an alternating
sum over subsets. We show that all contributing terms have the same
power of $q$, and then identify the subsets responsible for the
cancellation.

\begin{proof}[Proof of \Cref{thm:atomic-catalan-duality}]
By duality, it suffices to prove \eqref{eq: CONJ A} for $k=2$.
By homogeneity, we may assume that $|\lambda|=|\mu|=d$. 
For $I\subseteq S(\mu)$, recall that
\[
\gamma_I=\mu+\sum_{i\in I}\alpha_i
\qquad\text{and}\qquad
\nu_I=\sort(\gamma_I).
\]
We set
\[
B(\lambda,\mu)=\{I\subseteq S(\mu):\nu_I\preceq\lambda\}.
\]
Then
\begin{equation}\label{eq:pairing-expansion}
\begin{aligned}
\pair{\NN_\lambda^{(2)}}{H_{\Psi_2(\mu),\mu}}
&=\sum_{I\subseteq S(\mu)}(-q)^{|I|}
  \pair{\NN_\lambda^{(2)}}{F_{\gamma_I}}\\
&=\sum_{I\subseteq S(\mu)}(-q)^{|I|}
  \pair{\NN_\lambda^{(2)}}{q^{\operatorname{inv}(\gamma_I)}F_{\nu_I}}\\
&=\sum_{I\in B(\lambda,\mu)}(-q)^{|I|}
  q^{\operatorname{inv}(\gamma_I)}q^{\height(\lambda-\nu_I)}\\
&=\sum_{I\in B(\lambda,\mu)}(-1)^{|I|}
  q^{\height(\nu_I-\mu)}q^{\height(\lambda-\nu_I)}\\
&=q^{\height(\lambda-\mu)}
  \sum_{I\in B(\lambda,\mu)}(-1)^{|I|}.
\end{aligned}
\end{equation}

The first equality uses \Cref{prop:H-in-F}, and the second
uses \eqref{eq:sort}. The third follows from \Cref{lem:basic}
and \Cref{rem:nonpartition-labels}. The fourth uses
\eqref{eq:height}, and the fifth uses the linearity of height.

We now describe the set $B(\lambda,\mu)$. For $1\leq r \leq n$, put
\[
t_r=\sum_{j=1}^r(\lambda_j-\mu_j).
\]
Here $t_n=0$, and $\mu\preceq\lambda$ if and only if
$t_r\ge0$ for every $1\le r<n$.

For each $I\subseteq S(\mu)$, let $\delta_r(I)=1$ if $r\in I$
and $\delta_r(I)=0$ otherwise; in particular, $\delta_n(I)=0$. Since the sum of the first $r$ coordinates of $\alpha_i=e_i-e_{i+1}$
is $1$ if $i=r$ and $0$ otherwise, the definition of $\gamma_I$ gives
\[
\sum_{j=1}^r(\gamma_I)_j
=\sum_{j=1}^r\mu_j+\delta_r(I).
\]
Consequently, for $I\subseteq S(\mu)$, \eqref{eq:bounds} gives
\[
\begin{aligned}
I\in B(\lambda,\mu)
&\quad\Longleftrightarrow\quad \nu_I\preceq\lambda\\
&\quad\Longleftrightarrow\quad \gamma_I\preceq\lambda\\
&\quad\Longleftrightarrow\quad
\delta_r(I)\le t_r
\quad\text{for every }1\leq r \leq  n.
\end{aligned}
\]

If $\mu\not\preceq\lambda$, some $t_r$ is negative.
Since $\delta_r(I)\ge0$, no subset satisfies these inequalities.
Thus $B(\lambda,\mu)=\varnothing$ and
$\pair{\NN_\lambda^{(2)}}{H_{\Psi_2(\mu),\mu}}=0$.

Suppose now that $\mu\preceq\lambda$, so all $t_r$ are
nonnegative integers. Define
\[
C(\lambda,\mu)=\{r\in S(\mu) \mid t_r>0\}.
\]
Since $\delta_r(I)$ is either zero or one, an index
$r\in S(\mu)$ may belong to $I$ exactly when $t_r>0$.
The inequalities at indices outside $S(\mu)$ hold automatically.
Therefore
\[
B(\lambda,\mu)=\{I\mid  I\subseteq C(\lambda,\mu)\}.
\]
Consequently, our computation in \eqref{eq:pairing-expansion} becomes
\begin{equation}\label{eq:pairing-subsets}
  \pair{\NN_\lambda^{(2)}}{H_{\Psi_2(\mu),\mu}}
=q^{\height(\lambda-\mu)}
\sum_{I\subseteq C(\lambda,\mu)}(-1)^{|I|}.
\end{equation}

If $\lambda=\mu$, then every $t_r$ is zero, so
$C(\lambda,\mu)=\varnothing$.
The sum in \eqref{eq:pairing-subsets} then has a single term, equal to one,
and $\height(\lambda-\mu)=0$.
Hence $\pair{\NN_\lambda^{(2)}}{H_{\Psi_2(\mu),\mu}}=1$.

Finally, suppose $\mu\prec\lambda$.
We show that $C(\lambda,\mu)$ is nonempty.
Choose the smallest $r$ with $t_r>0$; necessarily $r<n$ because $t_n=0$.
If $r=1$, then $r\in S(\mu)$ by definition.
If $r>1$, the equalities $t_1=\cdots=t_{r-1}=0$
imply $\lambda_j=\mu_j$ for every $j<r$.
Moreover, $t_r>0$ implies $\lambda_r>\mu_r$. Thus
\[
\mu_{r-1}=\lambda_{r-1}\ge\lambda_r>\mu_r,
\]
so again $r\in S(\mu)$.
In either case, $r\in C(\lambda,\mu)$.
Pair every subset of $C(\lambda,\mu)$ not containing $r$ with
the subset obtained by adjoining $r$. The two signs are opposite,
so the sum in \eqref{eq:pairing-subsets} vanishes. Hence
$\pair{\NN_\lambda^{(2)}}{H_{\Psi_2(\mu),\mu}}=0$, completing the proof.
\end{proof}

\subsection{Computing the atomic decomposition}\label{subsec:worked-example}

By \Cref{cor:atomic-tableau-formula}, the coefficient of $\NN^{(2)}_\mu$ in the atomic decomposition of $s_\lambda$ is the sum of $q^{\charge(T)}$ over the $\mathbf n(\Psi_2(\mu))$-katabolizable tableaux of shape $\lambda$ and content $\mu$. We describe when a tableau is katabolizable and conclude with an example illustrating how to obtain the atomic decomposition using katabolism. 

\begin{definition}\label{def:tabloid}
    A \emph{tabloid} of shape $\alpha\in\mathbb Z_{\ge0}^n$ is an ordered list of weakly increasing words $T^1,\ldots,T^n$ on $\{1,\ldots,n\}$ with $|T^r|=\alpha_r$. We draw these words as left-justified rows, with $T^1$ at the top. In examples we write $T=\tab{T^1;\dots;T^n}$, omitting trailing empty rows. Its \emph{row word} is $\row(T)=T^n\cdots T^2T^1$, and its \emph{content} is the vector $\mu=(\mu_1,\ldots,\mu_n)$ in which $\mu_j$ counts the occurrences of $j$ in $T$.

    A \emph{semistandard Young tableau} is a tabloid whose shape is a partition and whose entries increase strictly down each column. For a partition $\lambda$, we write $\SSYT(\lambda)$ for the set of semistandard Young tableaux of shape $\lambda$, and $\SSYT(\lambda,\mu)$ for the subset of content $\mu$.
\end{definition}

For a word $u$, let $P(u)$ denote its \emph{insertion tableau}, obtained by applying Schensted row insertion algorithm. 
For a word or tabloid $x$ with no letter $1$, let $\delta(x)$ denote the result of subtracting $1$ from each letter.

By \cref{eq:S,eq:atomic-katabolism-parameters}, the parameter $n_i(\Psi_2(\mu))$ is $2$ for $i\in S(\mu)$ and $1$ otherwise. These two values give the two cases in the following test.

\begin{definition}\label{def:BMP}
    Let $\lambda$ and $\mu$ be partitions of the same size with at most $n$ parts, and let $T\in\SSYT(\lambda,\mu)$. Set $B_1=T$. At stage $i$, for $1\le i<n$, proceed as follows.
    \begin{enumerate}
        \item\label{item:BMP1} Write the first row of $B_i$ as $1^m A$, where $A$ contains no $1$'s. Let $D$ be the second row and $L$ the row word of the rows below $D$. A missing row or row word is read as the empty word.
        \item\label{item:BMP2} If $i\in S(\mu)$ and $A$ contains a $2$, reject $T$ at stage $i$ and stop.
        \item\label{item:BMP3} Otherwise $T$ passes stage $i$. Form
        \[
            B_i'=\begin{cases}
                (D,P(AL)), & i\in S(\mu),\\
                P(ALD), & i\notin S(\mu),
            \end{cases}
        \]
        where $(D,P(AL))$ places the row $D$ above the tableau $P(AL)$, even when $D$ is empty.
        \item\label{item:BMP4} Set $B_{i+1}=\delta(B_i')$.
    \end{enumerate}
    The tableau $T$ is \emph{$\mathbf n(\Psi_2(\mu))$-katabolizable} if it passes all $n-1$ stages.
\end{definition}

\begin{remark}\label{rem:BMP}
Our definition of a $\mathbf n(\Psi_2(\mu))$-katabolizable tableau differs from that in \cite[Definitions~2.13 and~2.15]{BMP24}, but the two tests are equivalent. In the latter, one deletes the $1$'s, moves the remaining first row $A$ to the bottom, subtracts $1$ from each letter, and inserts the bottom row by columns starting at row $n_i$. The test requires all the new $1$'s to lie in the first row.

Suppose that the preceding stages have passed. By \Cref{lem:rowmin}, all the old $1$'s are in the first row, the rows below it form a tableau, and every letter of $L$ is at least $3$. Relabeling commutes with insertion, so we may subtract $1$ at the end. Inserting $A$ by columns from right to left into a tableau $Q$ gives $P(A\,\row(Q))$ \cite[\S A.2]{Fulton_1996}. If $n_i=1$, the rows into which we insert have row word $LD$, so we obtain $P(ALD)$. Its entries are at least $2$, hence all its $2$'s lie in the first row and the stage passes. If $n_i=2$, the row $D$ stays in place, even when empty, and we obtain $(D,P(AL))$. Since $L$ contains no $2$'s and insertion preserves content, a $2$ occurs below $D$ exactly when $A$ contains a $2$. After relabeling, such a $2$ becomes a $1$ below the first row. Thus the two tests reject at the same stage and give the same tabloid at every successful stage.
\end{remark}

\begin{example}\label{ex:s321}
    Let $n=4$ and $\lambda=(3,2,1)$. In a semistandard tableau every entry in row $r$ is at least $r$. Thus the entries $1,\ldots,r$ occupy boxes in the first $r$ rows, which gives $\mu\preceq\lambda$. The partitions of $6$ with at most four parts satisfying this condition are $(3,2,1,0)$, $(3,1,1,1)$, $(2,2,2,0)$ and $(2,2,1,1)$. For each such content, the $\mu_1$ copies of $1$ fill the leftmost boxes of the top row. Filling the remaining boxes gives the nine semistandard tableaux in the table. A $\times$ in the $B_{i+1}$ column means that $T$ is rejected at stage $i$, a dash marks a stage never reached, and $\varnothing$ denotes the empty tableau. The last column gives the contribution to $a_{\lambda,\mu}^{(2)}(q)$.
    \[
        \setlength{\arraycolsep}{4pt}
        \begin{array}{c c c | c c c | c}
            \mu & S(\mu) & T & B_2 & B_3 & B_4 & \text{contribution}\\\hline
            (3,2,1,0)&\{1,2,3\}&\tab{111;22;3}&\tab{11;2}&\tab{1}&\varnothing&1\\
            (3,1,1,1)&\{1,2\}&\tab{111;23;4}&\tab{12;3}&\times&\text{--}&0\\
                     &&\tab{111;24;3}&\tab{13;2}&\tab{1;2}&\tab{1}&q\\
            (2,2,2,0)&\{1\}&\tab{112;23;3}&\times&\text{--}&\text{--}&0\\
                     &&\tab{113;22;3}&\tab{11;22}&\tab{11}&\varnothing&q\\
            (2,2,1,1)&\{1,3\}&\tab{112;23;4}&\times&\text{--}&\text{--}&0\\
                     &&\tab{112;24;3}&\times&\text{--}&\text{--}&0\\
                     &&\tab{113;22;4}&\tab{11;23}&\tab{12}&\times&0\\
                     &&\tab{114;22;3}&\tab{11;2;3}&\tab{1;2}&\tab{1}&q
        \end{array}
    \]
    For example, $\tab{111;23;4}$ is rejected at stage $2$ because $2\in S(\mu)$ and the first row of $B_2=\tab{12;3}$ contains a $2$.

    For $T=\tab{113;22;4}$ we have $S(\mu)=\{1,3\}$ and
    \[
        B_1=\ytableaushort{113,22,4}
        \longrightarrow B_1'=\ytableaushort{22,34}
        \xrightarrow{\ \delta\ } B_2=\ytableaushort{11,23}
        \longrightarrow B_2'=\ytableaushort{23}
        \xrightarrow{\ \delta\ } B_3=\ytableaushort{12}\,;
    \]
    at stage $3$ we have $A=2$ and $3\in S(\mu)$, so $T$ is rejected.

    The tableau $T=\tab{114;22;3}$, with $S(\mu)=\{1,3\}$, passes all three stages.
    \begin{align*}
        B_1=\ytableaushort{114,22,3}
        &\longrightarrow B_1'=\ytableaushort{22,3,4}
        \xrightarrow{\ \delta\ } B_2=\ytableaushort{11,2,3}
        \longrightarrow B_2'=\ytableaushort{2,3}\\
        &\xrightarrow{\ \delta\ } B_3=\ytableaushort{1,2}
        \longrightarrow B_3'=\ytableaushort{2}
        \xrightarrow{\ \delta\ } B_4=\ytableaushort{1}\,.
    \end{align*}
    At stage $1$ we have $A=4$, $D=22$ and $L=3$, so $B_1'=(22,P(43))$. At stage $2$, since $2\notin S(\mu)$, we have $B_2'=P(ALD)=P(32)$.

    We compute the Lascoux--Sch\"utzenberger charge on the row word of $T$ as in \cite[\S3.6]{SW00}. For instance, the row word of $\tab{114;22;3}$ is $322114$. Its two charge subwords, $3214$ and $21$, have charges $1$ and $0$, respectively, so this tableau contributes $q$.
    Similarly, the row words $322111$, $324111$ and $322113$ split into the standard subwords $(321,21,1)$, $(3241,1,1)$ and $(321,213)$, so their charges are $0$, $1$ and $1$.
    Hence
    \[
        s_{(3,2,1)}=\NN^{(2)}_{(3,2,1)}+q\,\NN^{(2)}_{(3,1,1,1)}+q\,\NN^{(2)}_{(2,2,2)}+q\,\NN^{(2)}_{(2,2,1,1)}.
    \]
\end{example}

\section{The modified crystal of Lecouvey and Lenart}

We recall the modified crystal graph of Lecouvey and Lenart in type~$A$.
In \Cref{lem:Hcond} we show that a tableau $T$ of partition content $\mu$
is the head of its connected component if and only if $E_{i,i+1}(T)=0$
for every $i\in S(\mu)$. These are precisely the indices at which the
katabolism test of \Cref{def:BMP} can reject a tableau.
Throughout this section $n\geq2$, and partitions are padded with zeros to length~$n$.
We begin by recalling the usual crystal operators. 

\begin{definition}
Let $u$ be a word on $\{1,\ldots,n\}$ and let $1\leq j<n$.
In the subword consisting of the letters $j$ and $j+1$, successively cancel
adjacent pairs $(j+1)j$. The unmatched letters form a word $j^r(j+1)^s$.
The operator $\te_j$ changes the leftmost unmatched $j+1$ into $j$, and
$\tf_j$ changes the rightmost unmatched $j$ into $j+1$. If the required
letter is absent, the corresponding operator gives zero. The reflection
$\sigma_j$ replaces the unmatched letters by $j^s(j+1)^r$ in the same
positions and fixes all other letters. We write $\eps_j(u)=s$.
\end{definition}

We apply these operators to a tableau $T$ by acting on its row word.
Whenever the result is nonzero, it is the row word of a tableau of the
same shape as $T$ \cite[Theorem~5.5.1(i)]{lothaire2002algebraic}.
For a partition $\lambda$, we write $\mathcal B(\lambda)$ for the
usual type~$A_{n-1}$ crystal on all semistandard tableaux of shape
$\lambda$ with entries in $\{1,\ldots,n\}$. Its $j$-arrows are
$T\to\tf_j(T)$ whenever $\tf_j(T)\ne0$.
We write $\eps_j(T)=\eps_j(\row(T))$. In particular, $\eps_1(T)$ is
the number of $2$'s in the first row. Indeed, every $2$ in the second
row has a $1$ above it, so all such $2$'s are matched when the first
row is read. The remaining $2$'s lie in the first row and are unmatched.

For a word or tableau $u$, we write $\wt(u)$ for its content, so that
the $j$-th coordinate of $\wt(u)$ is the number of occurrences of $j$ in $u$.

\begin{lemma}\label{lem:crystal}
Let $u$ be a word on $\{1,\ldots,n\}$ and let $1\leq j<n$.
\begin{enumerate}
\item\label{item:crystal1} Row insertion commutes with $\te_j$, $\tf_j$ and $\sigma_j$.
In particular, $\eps_j(P(u))=\eps_j(u)$.
\item\label{item:crystal2} The reflections $\sigma_j$ define an action of
$S_n$ on words and tableaux. For every $v\in S_n$, we have
$\wt(v\cdot u)=v(\wt(u))$, where $S_n$ acts on weights by permuting
coordinates.
\end{enumerate}
\end{lemma}
\begin{proof}
The first assertion follows from \cite[Theorem~5.5.1(ii)]{lothaire2002algebraic}.
The reflections satisfy the Coxeter relations by \cite[Theorem~5.6.3]{lothaire2002algebraic},
and $\sigma_j$ interchanges the multiplicities of $j$ and $j+1$.
\end{proof}

\begin{definition}[Modified crystal operators]
For $1\leq p<q\leq n$, choose $w\in S_n$ with $w(1)=p$ and $w(2)=q$, and set
\[
 E_{pq}=w\te_1w^{-1},\qquad F_{pq}=w\tf_1w^{-1}.
\]
In type~$A$ these operators are independent of the choice of $w$
\cite[Remark~5.1]{LL21}. Indeed, if $w'$ is another such choice, then $w^{-1}w'$ fixes $1$ and $2$. This stabilizer is generated by the $s_j$ with $j\geq3$, whose reflections act on letters disjoint from $\{1,2\}$ and hence commute with $\te_1$ and $\tf_1$. For a word or a tableau $u$, put
$\eps_{pq}(u)=\max\{k\geq0\mid E_{pq}^k(u)\ne0\}$.
\end{definition}

Since $\te_1$ and $\tf_1$ are partial inverses, so are $E_{pq}$ and $F_{pq}$.
When nonzero, $E_{pq}$ raises the weight by $e_p-e_q$ and $F_{pq}$ lowers
it by the same root, where $e_1,\ldots,e_n$ are the standard coordinate vectors.
Taking $w=1$ gives $E_{12}=\te_1$. However, for $i>1$ the operator
$E_{i,i+1}$ need not coincide with $\te_i$. For example, let $T=\tab{13;2}$,
with row word $213$. Then $\te_2(T)=\tab{12;2}$. Both $\sigma_1$ and
$\sigma_2$ fix $T$, and $\te_1(T)=0$, so taking $w=s_1s_2$ in the
definition of $E_{23}$ gives $E_{23}(T)=0$.

\begin{definition}\label{def:graph}
Let $\lambda$ be a partition. The vertices of $\mathcal B(\lambda)^+$
are the tableaux of shape $\lambda$ and partition content. There is an
arrow $T\to F_{pq}(T)$ if $F_{pq}(T)\ne0$ and $\wt(T)$ covers
$\wt(F_{pq}(T))$ in the dominance order on partitions.
\end{definition}

\begin{theorem}[{\cite[Theorem~6.5]{LL21}}]\label{thm:LL}
The weight map identifies each connected component of $\mathcal B(\lambda)^+$
with an interval in the dominance order. Its unique vertex of maximal
weight is called its \emph{head}.
\end{theorem}

Since the arrows point downwards, the head is the unique vertex of its
component with no incoming arrow. Thus a tableau $T$ of content $\mu$ is
a head if and only if $E_{pq}(T)=0$ for every $p<q$ such that
$\mu+e_p-e_q$ is a partition covering $\mu$.
Once $\mu+e_p-e_q$ is known to be a partition, Brylawski's criterion \cite[Proposition~2.3]{BRY73} says that it covers $\mu$ if and only if $q=p+1$ or $\mu_p=\mu_q$.

\begin{example}\label{ex:modcrys}
Take $\lambda=(3,2,1)$ and $T=\tab{111;22;3}$ on the alphabet $\{1,2,3,4\}$.
To compute $F_{24}(T)$, take $w=s_1s_3s_2$. Then $w^{-1}$ sends
$\row(T)=322111$ to $433113$, and $\tf_1$ sends this to $433123$.
Applying $w$ gives $423111$. Computing $F_{14}(T)$ in the same way gives
\[
 F_{24}(T)=\tab{111;23;4},\qquad F_{14}(T)=\tab{112;23;4}.
\]
The first operator gives an arrow because $(3,2,1,0)$ covers $(3,1,1,1)$.
The second gives a tableau of content $(2,2,1,1)$, with $(3,1,1,1)$
strictly between the two weights. Hence only the first arrow occurs in
$\mathcal B(\lambda)^+$.
\end{example}

\begin{lemma}\label{lem:Epq}
Let $1\leq p<q\leq n$ and let $u$ be a word or a tableau on $\{1,\ldots,n\}$.
\begin{enumerate}
\item\label{item:Epq3} If $v\in S_n$ and $v(p)<v(q)$, then
$vE_{pq}v^{-1}=E_{v(p),v(q)}$ and
$\eps_{v(p),v(q)}(v\cdot u)=\eps_{pq}(u)$.
\item\label{item:Epq4} The operators $E_{pq}$ commute with insertion,
and $\eps_{12}=\eps_1$.
\end{enumerate}
\end{lemma}
\begin{proof}
If $w(1)=p$ and $w(2)=q$, then $vw$ sends $1,2$ to $v(p),v(q)$,
respectively. This gives the first assertion by conjugation. The second
follows from \Cref{lem:crystal} and $E_{12}=\te_1$.
\end{proof}

Let $\mu$ be a partition and write
$\Stab(\mu)=\{v\in S_n\mid v\mu=\mu\}$ for its stabilizer
under the action of $S_n$ by permutation of coordinates.
If $T\in\SSYT(\lambda,\mu)$, then every element of $\Stab(\mu)$ fixes $T$.
Indeed, $\Stab(\mu)$ is generated by the $s_j$ with
$\mu_j=\mu_{j+1}$, and the $\{j,j+1\}$-subword then has equally many unmatched $j$'s and unmatched $(j+1)$'s. 
By \Cref{lem:Epq}, we may therefore
permute indices within a block of equal parts when testing whether
$E_{pq}(T)$ vanishes, provided their images remain in increasing order.

\begin{lemma}\label{lem:inh}
Suppose that $T$ has partition content $\mu$ and $E_{pq}(T)\ne0$.
Then $E_{rs}(T)\ne0$ for every $p\leq r<s\leq q$.
\end{lemma}
\begin{proof}
Let $\lambda$ be the shape of $T$, set $U=E_{pq}(T)$, and take $p<k<q$. The weight of $U$ pairs with
$e_p-e_k$ and $e_k-e_q$ to give $\mu_p-\mu_k+1$ and $\mu_k-\mu_q+1$,
respectively. Both are positive because $\mu$ is a partition. We can therefore apply \cite[Theorem~5.3(1)(i)]{LL21} to $U$ in the full crystal $\mathcal B(\lambda)$, with the two roots in either order. This gives
\[
 F_{pk}F_{kq}(U)=F_{kq}F_{pk}(U)=F_{pq}(U)=T.
\]
Taking partial inverses shows that $E_{pk}(T)$ and $E_{kq}(T)$ are
both nonzero. Splitting first at $r$ if $p<r$, and then at $s$ if
$s<q$, gives the assertion.
\end{proof}

Recall from \eqref{eq:S} that $S(\mu)$ consists of the indices $i<n$
which begin a maximal block of equal parts of $\mu$.

\begin{proposition}\label{lem:Hcond}
Let $T\in\SSYT(\lambda,\mu)$ have partition content $\mu$. Then $T$ is
a head of $\mathcal B(\lambda)^+$ if and only if $E_{i,i+1}(T)=0$ for
every $i\in S(\mu)$.
\end{proposition}
\begin{proof}
If $T$ is not a head, an incoming arrow gives a pair $p<q$ such that
$E_{pq}(T)\ne0$ and $\mu+e_p-e_q$ covers $\mu$.
Taking $(r,s)=(p,p+1)$ in \Cref{lem:inh} gives $E_{p,p+1}(T)\ne0$.
Since $\mu+e_p-e_q$ is a partition, either $p=1$ or
$\mu_{p-1}>\mu_p$. Thus $p\in S(\mu)$, as required.

Conversely, suppose that $E_{i,i+1}(T)\ne0$ for some $i\in S(\mu)$.
Let $b$ be the largest index such that $\mu_b=\mu_{i+1}$. By the definition of $b$,
we may choose $v\in\Stab(\mu)$ with $v(i)=i$ and $v(i+1)=b$.
Since $v\cdot T=T$, \Cref{lem:Epq} gives $E_{i,b}(T)\ne0$.
This tableau has weight $\mu+e_i-e_b$, so $\mu_b>0$. 
By the choice of $b$, either $b=n$ or $\mu_b>\mu_{b+1}$, so we may remove a box from row $b$.
Since $i\in S(\mu)$, either $i=1$ or $\mu_{i-1}>\mu_i$, so we may add a box to row $i$.
In particular, $\mu+e_i-e_b$ is a partition. 
If $b=i+1$ or $\mu_i=\mu_b$, then $\mu+e_i-e_b$ covers $\mu$ by Brylawski's criterion
\cite[Proposition~2.3]{BRY73}. The pair $(i,b)$ therefore gives the required incoming arrow to $T$.

Otherwise, $\mu+e_i-e_b$ does not cover $\mu$, so we use the pair $(i+1,b)$.
Since $i+1<b$, \Cref{lem:inh} applied to $E_{i,b}(T)\ne0$ gives $E_{i+1,b}(T)\ne0$.
Moreover, $\mu_i>\mu_{i+1}=\mu_b$, so we may add the box removed from row $b$ to row $i+1$.
The resulting partition $\mu+e_{i+1}-e_b$ covers $\mu$ by the equal-parts case of Brylawski's criterion.
Thus $(i+1,b)$ gives an incoming arrow to $T$.
\end{proof}

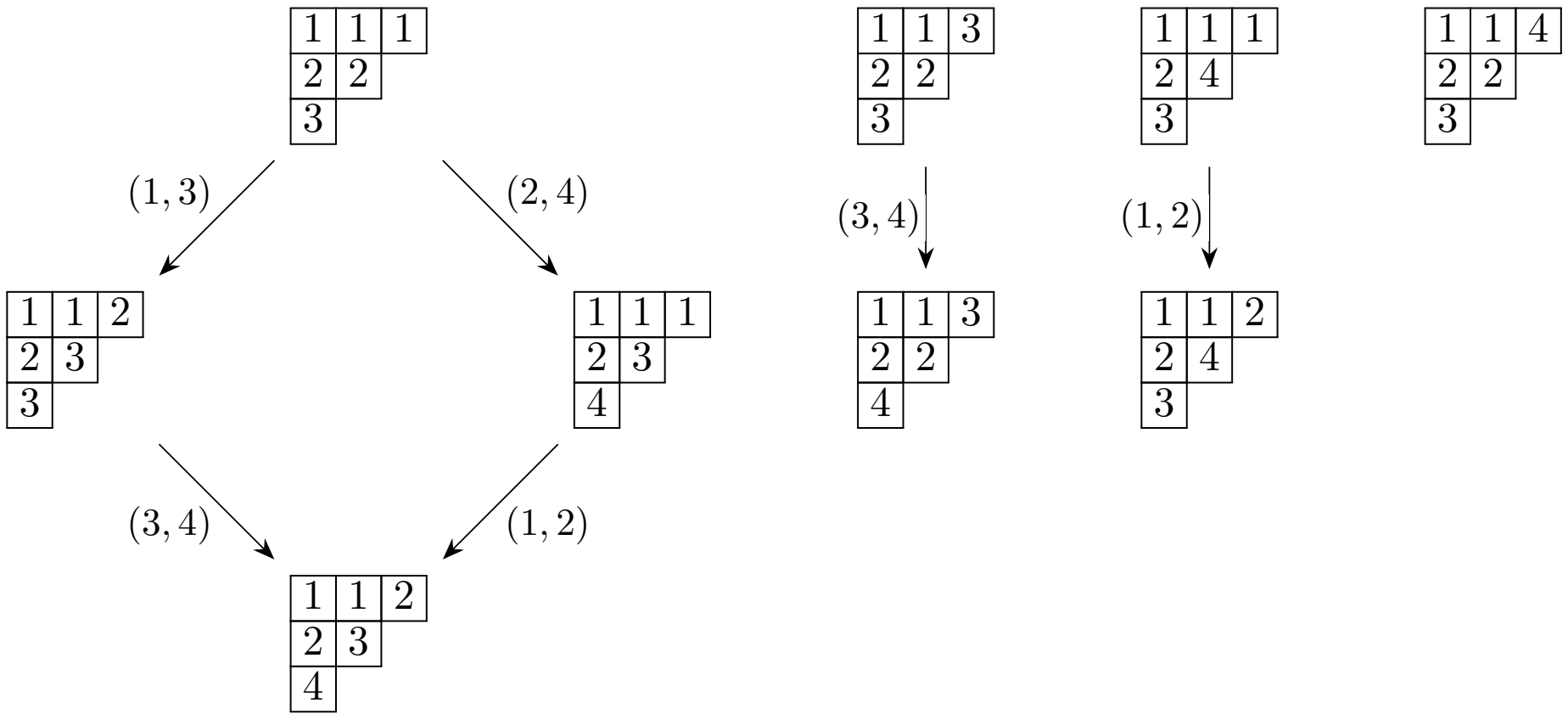
\begin{figure}[ht]
    \centering
    \resizebox{0.7\textwidth}{!}{\begin{tikzpicture}[
        tableau/.style={
            inner sep=0pt,
            outer sep=0pt
        },
        arrow/.style={
            -{Stealth[length=2mm]},
            thin,
            shorten <=2mm,
            shorten >=2mm
        },
        edge label/.style={
            font=\small,
            fill=white,
            inner sep=1pt
        }
    ]

    \ytableausetup{
        boxsize=4mm,
        centertableaux
    }

    \node[tableau] (A) at (0,0) {
        $\begin{ytableau}
            1 & 1 & 1 \\
            2 & 2 \\
            3
        \end{ytableau}$
    };

    \node[tableau] (B) at (-2.6,-2.6) {
        $\begin{ytableau}
            1 & 1 & 2 \\
            2 & 3 \\
            3
        \end{ytableau}$
    };

    \node[tableau] (C) at (2.6,-2.6) {
        $\begin{ytableau}
            1 & 1 & 1 \\
            2 & 3 \\
            4
        \end{ytableau}$
    };

    \node[tableau] (D) at (0,-5.2) {
        $\begin{ytableau}
            1 & 1 & 2 \\
            2 & 3 \\
            4
        \end{ytableau}$
    };

    \draw[arrow]
        (A.south west) --
        node[edge label, above left] {$(1,3)$}
        (B.north east);

    \draw[arrow]
        (A.south east) --
        node[edge label, above right] {$(2,4)$}
        (C.north west);

    \draw[arrow]
        (B.south east) --
        node[edge label, below left] {$(3,4)$}
        (D.north west);

    \draw[arrow]
        (C.south west) --
        node[edge label, below right] {$(1,2)$}
        (D.north east);

    \node[tableau] (E) at (5.2,0) {
        $\begin{ytableau}
            1 & 1 & 3 \\
            2 & 2 \\
            3
        \end{ytableau}$
    };

    \node[tableau] (F) at (5.2,-2.6) {
        $\begin{ytableau}
            1 & 1 & 3 \\
            2 & 2 \\
            4
        \end{ytableau}$
    };

    \draw[arrow]
        (E.south) --
        node[edge label, left] {$(3,4)$}
        (F.north);

    \node[tableau] (G) at (7.8,0) {
        $\begin{ytableau}
            1 & 1 & 1 \\
            2 & 4 \\
            3
        \end{ytableau}$
    };

    \node[tableau] (H) at (7.8,-2.6) {
        $\begin{ytableau}
            1 & 1 & 2 \\
            2 & 4 \\
            3
        \end{ytableau}$
    };

    \draw[arrow]
        (G.south) --
        node[edge label, left] {$(1,2)$}
        (H.north);

    \node[tableau] (I) at (10.4,0) {
        $\begin{ytableau}
            1 & 1 & 4 \\
            2 & 2 \\
            3
        \end{ytableau}$
    };

    \end{tikzpicture}}
    \caption{The modified crystal graph for $\lambda=(3,2,1)$ on the alphabet $\{1,2,3,4\}$.}
    \label{fig:modified-crystal}
\end{figure}

\begin{example}
Consider the two tableaux of shape $(3,2,1)$ and content $\mu=(2,2,2,0)$
in \Cref{fig:modified-crystal}. Since $S(\mu)=\{1\}$, the only operator
in \Cref{lem:Hcond} is $E_{12}=\te_1$. The first row of $\tab{113;22;3}$
contains no $2$, so this tableau is a head. The first row of
$\tab{112;23;3}$ contains a $2$, so this tableau has an incoming arrow.
\end{example}

\section{Proof of Theorem~\ref{thm:atomic-heads-intro}}

By \Cref{lem:Hcond}, a tableau $T$ of content $\mu$ is a head if and only if $E_{i,i+1}(T)=0$ for every $i\in S(\mu)$. We show that, whenever the katabolism test reaches such an index $i$, $T$ passes stage $i$ if and only if $E_{i,i+1}(T)=0$. We first prove an identity for words on three letters and describe the tabloids that arise during katabolism. We then use these results to express $\varepsilon_{i,i+1}(T)$ in terms of the number of $2$'s in the first row of the current tabloid.

\subsection{A three-letter identity and the stages of katabolism}\label{sec:Three-letter}\label{sec:katabolism}

We first compute $\varepsilon_{23}$ for a word of the form $B1^aA$. This is the form
of the row word that we will encounter at a stage of katabolism.

\begin{lemma}\label{lem:3lap}
    Let $u=B1^aA$ have content $(a,b,c)$ with $a\geq b\geq c$, where $B$ has letters in $\{2,3\}$ and $A=2^x3^y$. Then
    \begin{equation}
        \varepsilon_{23}(u)=\min\{a-b+x,\varepsilon_2(AB)\}.
    \end{equation}
\end{lemma}

\begin{proof}
We want to compute $\varepsilon_{23}(u)$ for the word $u=B1^aA$.
Taking $w=s_1s_2$ in the definition of $E_{23}$ gives
\[
  \varepsilon_{23}(u)=\varepsilon_1\bigl(\sigma_2\sigma_1(u)\bigr).
\]
Therefore we need to count the unmatched $2$'s in the $\{1,2\}$-subword of $\sigma_2\sigma_1(u)$.
To determine this word, let $\tau$ denote the rotation that moves the first $|B|$ letters to the end, so that $\tau(u)=1^aAB$. Since crystal reflections commute with cyclic rotation
\cite[Proposition~5.6.1]{lothaire2002algebraic}, we have
\[
  \sigma_2\sigma_1(u)=\tau^{-1}\bigl(\sigma_2\sigma_1(1^aAB)\bigr).
\]
We first compute $\sigma_2\sigma_1(1^aAB)$ and then undo the rotation before counting the unmatched $2$'s.

In the rotated word $1^aAB$, every $1$ precedes every $2$, so $\sigma_1$ changes the last $a-b$ letters of $1^a$ into $2$'s. Writing $L=a-b+x$, we obtain
\[
  \sigma_1(1^aAB)=1^b2^{a-b}AB=1^b2^L3^yB.
\]

We next apply $\sigma_2$ to the word $\sigma_1(1^aAB)$. Placing any sequence of $1$'s and $2$'s to the left of $AB$ leaves the number of unmatched $3$'s in the $\{2,3\}$-subword unchanged, since a $3$ can only pair with a $2$ to its right. As $\sigma_1(1^aAB)$ is obtained from $AB$ in this way, we have
\[
  \varepsilon_2\bigl(\sigma_1(1^aAB)\bigr)=\varepsilon_2(AB).
\]
Let $t$ denote this common value. In the $\{2,3\}$-subword of $1^b2^L3^yB$, successively cancel adjacent pairs $32$.
The remaining letters form $2^d3^t$. Before cancellation there are $a$ letters $2$ and $c$ letters $3$, so $d-t=a-c\geq 0$.
The reflection $\sigma_2$ replaces $2^d3^t$ by $2^t3^d$ in the same positions. It therefore keeps the first $t$ unmatched $2$'s and changes the remaining $d-t$ to $3$'s. Every $3$ stays fixed.

Since there is no $3$ to the left of $2^L$, this block consists of the first $L$ unmatched $2$'s. Exactly $m=\min\{L,t\}$ of them are among the first $t$, so the block becomes $2^m3^{L-m}$. The $L-m$ new $3$'s are followed by the original block $3^y$. Writing $\widehat B$ for the resulting suffix of length $|B|$, we obtain
\begin{equation}\label{eq:s2s1 de word}
  \sigma_2\sigma_1(1^aAB)
  =1^b\,(2^m3^{L-m})\,3^y\,\widehat B
  =1^b\,2^m3^{y+L-m}\,\widehat B.
\end{equation}
Of the $a-c$ unmatched $2$'s that change, $L-m$ lie in $2^L$ and the remaining $a-c-(L-m)$ are the rightmost unmatched $2$'s in the suffix $B$.

We now return to the original word $u=B1^aA$. Applying $\tau^{-1}$ to \eqref{eq:s2s1 de word} moves the suffix $\widehat B$ to the front and gives
\[
  \sigma_2\sigma_1(u)=\widehat B\,1^b\,2^m3^{y+L-m}.
\]
It remains to compute $\varepsilon_1(\sigma_2\sigma_1(u))$. Since $\sigma_2$ interchanges the numbers of $2$'s and $3$'s, the displayed word has $c$ letters $2$ in total. The $c-m$ letters $2$ in $\widehat B$ all pair with letters of $1^b$, since $c-m\leq b$. The $m$ letters $2$ to the right of $1^b$ are unmatched. It follows that
\[
  \varepsilon_{23}(u)=\varepsilon_1(\sigma_2\sigma_1(u))
  =m=\min\{a-b+x,\varepsilon_2(AB)\}.
\]
\end{proof}

We now turn to the tabloids in the katabolism test of \Cref{def:BMP}. We use the row
word convention of \Cref{def:tabloid} and identify tabloids that differ only by empty
rows at the bottom. We first recall the following properties of row insertion.

\begin{lemma}\label{lem:insertion}
    Let $u,u',w,w'$ be words and $Q$ a tableau.
    \begin{enumerate}
        \item\label{item: insertion1} $P(\row(Q))=Q$.
        \item\label{item: insertion1b} If $P(u)=P(u')$ and $P(w)=P(w')$, then $P(uw)=P(u'w')$.
        \item\label{item: insertion3} If $u$ has no letter $1$, then $P(\delta(u))=\delta(P(u))$.
        \item\label{item: insertion4} If every letter of the word $u$ is at least $m$, then every entry of row $t$ of $P(u)$ is at least $m+t-1$. In particular, all occurrences of the letter $m$ in $u$ lie in the first row of $P(u)$.
    \end{enumerate}
\end{lemma}
\begin{proof}
   For (\ref{item: insertion1}) and (\ref{item: insertion1b}) see \cite[Chapters~1--2 and Appendix A]{Fulton_1996}.
    Row insertion only compares letters, and $\delta$ is an order-preserving bijection between the alphabets involved; this gives (\ref{item: insertion3}).
    For (\ref{item: insertion4}), the columns of $P(u)$ strictly increase and their top entries are at least $m$.
\end{proof}

The next lemma describes the tabloids we obtain at each stage, assuming that all previous stages were successful.

\begin{lemma}\label{lem:rowmin}
    Let $\lambda$ and $\mu=(\mu_1,\dots,\mu_n)$ be partitions of the same size with at most $n$ parts, let $T\in\SSYT(\lambda,\mu)$, and let $B_1,B_2,\dots$ be the tabloids of \Cref{def:BMP} for $T$.
    Let $1\le i\le n-1$ and suppose that $T$ passes the stages $1,\dots,i-1$.
    Then
    \begin{enumerate}
        \item\label{item:rowmin1} $B_i$ has content $(\mu_i,\dots,\mu_n)$, written in the letters $1,\dots,n-i+1$;
        \item\label{item:rowmin2} every entry of row $r$ of $B_i$ is at least $r$;
        \item\label{item:rowmin3} the rows $2,3,\dots$ of $B_i$ form a tableau.
    \end{enumerate}
    In particular, $B_i$ has at most $n-i+1$ nonempty rows, and all its letters $1$ lie in its first row. Thus $m=\mu_i$ in \Cref{def:BMP}, and if stage $i$ passes, then $B_i'$ has no letter $1$, so $\delta(B_i')$ is defined.
\end{lemma}

\begin{proof}
    We induct on $i$; for $i=1$ the three properties hold because $B_1=T$ is a tableau of content $\mu$. 
    Suppose they hold for $B_i$ and stage $i$ passes. 
    By (\ref{item:rowmin2}), the letters of $D$ are at least $2$ and those of $L$ at least $3$; the letters of $A$ are at least $2$, and at least $3$ if $i\in S(\mu)$. 
    By \Cref{lem:insertion}(\ref{item: insertion4}), row $t$ of $P(AL)$ has entries at least $t+2$ if $i\in S(\mu)$, and row $t$ of $P(ALD)$ has entries at least $t+1$ otherwise. 
    Since $P(AL)$ is placed below $D$, subtracting $1$ gives (\ref{item:rowmin2}) for $B_{i+1}$, and its rows $2,3,\dots$ are either the tableau $\delta(P(AL))$ or rows of the tableau $\delta(P(ALD))$, which gives (\ref{item:rowmin3}). Insertion does not change the letters, so $B_{i+1}$ consists of the letters of $B_i$ other than its $1$'s, shifted by $-1$, which gives (\ref{item:rowmin1}).
    The last assertion follows from (\ref{item:rowmin1}) and (\ref{item:rowmin2}).
\end{proof}

\subsection{The katabolism test and the proof of Theorem~\ref{thm:atomic-heads-intro}}\label{sec:profile}

Let $T\in\SSYT(\lambda,\mu)$ and let $B_i$ be the tabloid reached after $T$ has passed
the first $i-1$ stages of \Cref{def:BMP}. Set $W_i=P(\row(B_i))$. We first express $\varepsilon_{rs}(T)$ in terms of $W_i$,
then take $(r,s)=(i,i+1)$ to obtain the criterion for passing stage $i$.

\begin{proposition}
    Let $\lambda$ and $\mu=(\mu_1,\dots,\mu_n)$ be partitions of the same size with at most $n$ parts, let $T\in\SSYT(\lambda,\mu)$, and let $1\le i\le n-1$ be such that $T$ passes the stages $1,\dots,i-1$ of \Cref{def:BMP}.
    Then, for every $i\leq r<s\leq n$,
    \begin{equation}\label{eq:erst}
        \varepsilon_{rs}(T)=\min\{\mu_{i-1}-\mu_r,\varepsilon_{r-i+1,s-i+1}(W_i)\},
    \end{equation}
    where $\mu_0=+\infty$ and $\min\{+\infty,t\}=t$.
\end{proposition}

\begin{proof}
We induct on $i$. For $i=1$ we have $W_1=P(\row(T))=T$. Suppose the formula holds
at stage $i$ and that $T$ passes this stage. Fix $i+1\leq r<s\leq n$ and write
$p=r-i+1$ and $q=s-i+1$, so that $2\leq p<q$. The row word of $B_i$ is $u=B1^aA$,
where $a=\mu_i$ and $B=LD$, with $A,D,L$ as in \Cref{def:BMP}.

To apply \Cref{lem:3lap}, move $p$ to position $2$ by successive adjacent transpositions, and then move $q$ to position $3$ in the same way. Let $v$ be the resulting permutation. Write $c_j=\mu_{i+j-1}$ for the multiplicity of $j$ in $u$. The first move carries $c_p$ to the left past $c_{p-1},\ldots,c_2$. The other multiplicities retain their relative order, so the second move carries $c_q$ past those originally in positions $2,\ldots,q-1$ other than $p$. Since $c_1\geq c_2\geq\cdots$, at each exchange the left multiplicity is at least the right one. Thus $\sigma_j$ changes only the rightmost unmatched $j$'s into $(j+1)$'s.

All these reflections have $j\geq2$, so the block of $1$'s stays fixed. Write $v(u)=\widehat B1^a\widehat A$. The suffix $A$ is weakly increasing. Within a weakly increasing factor, the unmatched $j$'s form a suffix of its block of $j$'s, so changing the rightmost ones preserves the order of the factor. It follows that $\widehat A$ is weakly increasing as well.

We can now restrict $v(u)$ to the letters $1,2,3$. For any word $w$, write $w|_{123}$
for this restriction. Since $\sigma_1$, $\sigma_2$ and $\varepsilon_1$ read only these
letters, $\varepsilon_{23}(w)=\varepsilon_1(\sigma_2\sigma_1(w))=\varepsilon_{23}(w|_{123})$.
In our case,
\[
  v(u)|_{123}=B'1^aA',\qquad B'=\widehat B|_{123},\quad A'=\widehat A|_{123}=2^x3^y.
\]
This word has content $(\mu_i,\mu_r,\mu_s)$. Since $W_i=P(u)$ and $v$ sends $p,q$ to
$2,3$, \Cref{lem:Epq} gives
$\varepsilon_{pq}(W_i)=\varepsilon_{23}(v(u))=\varepsilon_{23}(B'1^aA')$.
We claim that two successive stages are related by
\begin{equation}\label{eq:epqi}
  \begin{aligned}
  \varepsilon_{pq}(W_i)
    &=\min\{\mu_i-\mu_r+x,\,\varepsilon_2(A'B')\}\\
    &=\min\{\mu_i-\mu_r+x,\,\varepsilon_{p-1,q-1}(W_{i+1})\}.
  \end{aligned}
\end{equation}
The first equality follows from \Cref{lem:3lap} applied to $B'1^aA'$. For the second, we first express $W_{i+1}$ in terms of $AB$. Since stage $i$ passes, we have
\begin{equation}\label{eq:stage-row-word}
  W_{i+1}=P(\delta(AB)).
\end{equation}
Indeed, if $i\in S(\mu)$, then $\row(B_i')=\row(P(AL))D$, which is Knuth equivalentto $ALD=AB$ by \Cref{lem:insertion}. Otherwise $B_i'=P(ALD)$. Applying $\delta$,
which commutes with row insertion, gives \eqref{eq:stage-row-word} in both cases.

Since each reflection in $v$ ignores the $1$'s, deleting $1^a$ from $v(u)=\widehat B1^a\widehat A$ gives $v(BA)=\widehat B\widehat A$. Moving the first $|B|$ letters to the end commutes with $v$ by \cite[Proposition~5.6.1]{lothaire2002algebraic}, so $v(AB)=\widehat A\widehat B$. In particular, $A'B'=v(AB)|_{123}$.
Subtracting $1$ from each letter sends the subword of $v(AB)$ on $\{2,3\}$ to the
subword of $\delta(v(AB))$ on $\{1,2\}$ and preserves the pairing. The permutation on the new alphabet is
$\widetilde v(j)=v(j+1)-1$, so $\delta(v(AB))=\widetilde v(\delta(AB))$ and
$\widetilde v$ sends $p-1,q-1$ to $1,2$. It follows from \Cref{lem:Epq} and
\eqref{eq:stage-row-word} that
\[
  \varepsilon_2(A'B')=\varepsilon_1(\widetilde v(\delta(AB)))
  =\varepsilon_{p-1,q-1}(\delta(AB))=\varepsilon_{p-1,q-1}(W_{i+1}).
\]
This proves the second equality in \eqref{eq:epqi}. Applying the induction hypothesis to that identity gives
\[
  \varepsilon_{rs}(T)=\min\{\mu_{i-1}-\mu_r,\mu_i-\mu_r+x,
                             \varepsilon_{p-1,q-1}(W_{i+1})\}.
\]

If $i\in S(\mu)$, the fact that stage $i$ passes means that $A$ has no $2$'s. Each reflection used to obtain $\widehat A$ can only increase letters $j\geq2$, so $\widehat A$ also has no $2$'s and $x=0$. If $i\notin S(\mu)$, then
$\mu_{i-1}=\mu_i$ and $x\geq0$.
In either case we obtain
\[
  \varepsilon_{rs}(T)=\min\{\mu_i-\mu_r,\varepsilon_{r-i,s-i}(W_{i+1})\},
\]
which is \eqref{eq:erst} at stage $i+1$.
\end{proof}

We now specialize to the adjacent pair $(i,i+1)$.

\begin{theorem}\label{thm:stagewise}
    Let $\lambda$ and $\mu=(\mu_1,\dots,\mu_n)$ be partitions of the same size with at most $n$ parts, let $T\in\SSYT(\lambda,\mu)$, and let $1\le i\le n-1$ be such that $T$ passes the stages $1,\dots,i-1$ of \Cref{def:BMP}.
    Let $b_i$ be the number of $2$'s in the first row of $B_i$. Then
    \begin{equation}\label{eq:stage-adjacent}
        \varepsilon_{i,i+1}(T)=\begin{cases}
            b_1,&i=1,\\
            \min\{\mu_{i-1}-\mu_i,b_i\},& 2\leq i<n.
        \end{cases}
    \end{equation}
    In particular, if $i\in S(\mu)$, then $T$ passes stage $i$ if and only if $E_{i,i+1}(T)=0$.
\end{theorem}

\begin{proof}
Taking $r=i$ and $s=i+1$ in \eqref{eq:erst} leaves $\varepsilon_{12}(W_i)=\varepsilon_1(W_i)$
to compute. We claim that
\begin{equation}\label{eq:bi}
  \varepsilon_1(W_i)=b_i.
\end{equation}
By \Cref{lem:crystal}, we may compute $\varepsilon_1$ on $\row(B_i)$. All $\mu_i$
letters $1$ lie in the first row by \Cref{lem:rowmin}. The $2$'s in the lower rows
precede these $1$'s and are matched with them, since there are at most
$\mu_{i+1}\leq\mu_i$ such $2$'s. The $2$'s in the first row are therefore precisely the
unmatched ones. Substituting \eqref{eq:bi} in \eqref{eq:erst} gives the stated formula.

If $i\in S(\mu)$ and $i\geq2$, the gap
$\mu_{i-1}-\mu_i$ is strictly positive, so the minimum vanishes precisely when
$b_i=0$. The same conclusion holds for $i=1$. By \Cref{def:BMP}, this is precisely
the condition for passing stage $i$.
\end{proof}

We can now prove \Cref{thm:atomic-heads-intro}.

\begin{theorem}\label{thm:main} 
For all partitions $\lambda$ and $\mu$ of the same size with at most $n$ parts,
\[
\mathcal A_{BMP}(\lambda,\mu)=\mathcal A_{LL}(\lambda,\mu).
\]
\end{theorem}

\begin{proof}
If $T$ passes the katabolism test, it passes every stage
$i\in S(\mu)$. By \Cref{thm:stagewise}, $E_{i,i+1}(T)=0$ for each such $i$, so
$T$ is a head by \Cref{lem:Hcond}.

Conversely, if $T$ is a head, \Cref{lem:Hcond} gives $E_{i,i+1}(T)=0$ for every
$i\in S(\mu)$. If the test were to reject $T$, the first stage $i$ at which it fails
would belong to $S(\mu)$. Since $T$ passed all preceding stages, \Cref{thm:stagewise}
would give $E_{i,i+1}(T)\ne0$, a contradiction.
\end{proof}

\bibliographystyle{amsalpha}
\bibliography{references}

\end{document}